\documentclass[11pt,a4paper]{article}
\usepackage{epsf,epsfig,amsfonts,amsgen,amsmath,amstext,amsbsy,amsopn,amsthm,lineno}
\usepackage{color}
\usepackage{graphicx}
\usepackage{subfigure}
\usepackage{epstopdf}
\usepackage{authblk}
\usepackage{cite}
\usepackage{amsmath,amssymb,amsmath,amsfonts,amscd}
\usepackage{indentfirst,graphicx,epstopdf}
\usepackage{psfrag,ifpdf,enumerate}
\usepackage{color}
\usepackage[bookmarksnumbered, plainpages]{hyperref}
\usepackage[numbers,sort&compress]{natbib}
\usepackage[noend]{algpseudocode}
\usepackage{algorithmicx,algorithm}
\usepackage{psfrag}
\usepackage{color}
\usepackage{enumerate}
\usepackage{epstopdf}
\usepackage{amsmath}
\usepackage{tikz}
\usepackage{lineno}
\hypersetup{hidelinks}
\newtheorem{theorem}{Theorem}

\newtheorem{lemma}{Lemma}

\theoremstyle{definition}
\newtheorem{definition}{Definition}
\newtheorem{claim}{Claim}

\newtheorem{case}{Case}

\title{\Large Compatible spanning tours in edge-colored completed graphs\thanks{Supported by NSFC (Nos. 12131013, 12301456, 12471334, 12571378, 12671417).}}

\begin{document}
\date{}
\author[1,2]{\small Li Li}
\author[1]{\small Zhiwei Guo}
\author[2,3]{\small Ruonan Li}
\author[2,3]{\small Binlong Li}
\author[2,3]{\small Shenggui Zhang\thanks{Corresponding author. E-mail addresses: nwlily@yau.edu.cn (L. Li), zhiweiguo@yau.edu.cn (Z. Guo), rnli@nwpu.edu.cn (R. Li), binlongli@nwpu.edu.cn (B. Li), sgzhang@nwpu.edu.cn (S. Zhang).}}

\affil[1]{School of Mathematics and Computer Science, Yan'an University, Yan'an, Shaanxi 716000, P.R.~China}
\affil[2]{School of Mathematics and Statistics,
Northwestern Polytechnical University, Xi'an, Shaanxi 710129, P.R.~China}
\affil[3]{Xi'an-Budapest Joint Research Center for Combinatorics, Northwestern Polytechnical University, Xi'an, Shaanxi 710129, P.R.~China}
\maketitle

\begin{abstract}
\noindent
A compatible spanning circuit of an edge-colored graph is a closed trail that visits every vertex of the graph, subject to the condition that any two consecutive edges traversed have distinct colors. While the extremal cases of this problem, namely, the existence of compatible (properly colored) Hamilton cycles and compatible Euler tours, have been extensively investigated, the general case for compatible spanning circuits remains comparatively less understood. In this paper, we establish a necessary and sufficient condition for the existence of such a circuit in a complete graph with an arbitrary edge-coloring. Moreover, building upon this characterization, we develop a polynomial-time algorithm that not only decides the existence of a compatible spanning circuit but also constructs one whenever the condition is satisfied.


\end{abstract}

\section{Introduction}

In this paper, we consider only finite undirected graphs without loops or multiple edges. For terminology and notation not defined here, we refer the reader to Bondy and Murty~\cite{Bondy}.

Let $G$ be a graph. We denote by $V(G)$ and $E(G)$ the vertex set and edge set of $G$, respectively. A \emph{walk} in $G$ is a sequence of alternating vertices and edges, typically written as $W = v_1 v_2 \cdots v_\ell$, meaning that $v_iv_{i+1}$ is an edge of $G$ for $1\leq i\leq l-1$. A \emph{trail} is a walk with no repeated edges. If $G$ is connected, a \emph{spanning circuit} is a closed trail that visits every vertex of $G$, a \emph{tour} is a closed walk that traverses each edge of $G$ at least once, and an \emph{Euler tour} is a tour that traverses each edge exactly once. A graph is \emph{eulerian} if it admits an Euler tour.

A classical characterization of eulerian graphs states that a connected graph is eulerian if and only if every vertex has an even degree. Moreover, Fleury's algorithm (see~\cite{Bondy}) provides a polynomial-time method for finding an Euler tour in any eulerian graph.
Every spanning circuit corresponds to a spanning eulerian subgraph. A graph is \emph{supereulerian} if it contains a spanning eulerian subgraph. Pulleyblank \cite{Pulleyblank} proved that deciding supereulerianity is NP-complete. For an extensive overview of supereulerian graphs, we refer to Catlin's survey~\cite{Catlin} and its supplement by Lai et al.~\cite{Lai}.

An \emph{edge-coloring} of a graph $G$ is a mapping $c: E(G) \to \mathbb{N}$, where $\mathbb{N}$ denotes the set of natural numbers. An \emph{edge-colored graph} $G^c$ is a graph $G$ equipped with a fixed edge-coloring $c$. For a subset $S\subseteq V(G)$, we use $G[S]$ to denote the subgraph of $G$ induced by $S$ and $G^c[S]$ the edge-colored graph on $G[S]$, which inherits the edge-coloring of graph $G$. If $H$ is a subgraph of $G$, we use $G^c[H]$ for $G^c[V(H)]$, and  $C(H)$ and $c(H)$ to denote the set and the number of colors of $G^c[H]$, respectively. An edge-colored graph is called \emph{properly colored}  if adjacent edges receive distinct colors; \emph{rainbow} if all edges have pairwise distinct colors, i.e., $|c(G)| = |E(G)|$; and \emph{monochromatic} if all edges share the same color, i.e., $|c(G)| = 1$.

A pair of edges in a circuit is said to be \emph{consecutive} whenever they appear one閳ユ叧fter閳ユ叧nother on the trail. A circuit in an edge-colored graph $G^c$ is \emph{compatible} if every pair of consecutive edges have distinct colors. Thus, a cycle is compatible if and only if it is properly colored. Note that every properly colored circuit is compatible, but the converse need not hold. Consequently, compatible spanning circuits generalize properly colored spanning circuits. These structures arise naturally in various applications, including genetic and molecular biology~\cite{Pevzner, Szachniuk1, Szachniuk2}, printed circuit and wiring board design~\cite{Tseng}, and channel assignment in wireless networks~\cite{Ahuja, Sankararaman}.

Let $G^c$ be an edge-colored graph and let $v \in V(G)$. We denote by $N_G(v)$ the neighborhood of $v$ and set $d_G(v) = |N_G(v)|$. The \emph{color-neighborhood} of $v$ in $G^c$, denoted by $N_G^c(v)$, is the set of colors appearing on edges incident to $v$. The \emph{maximum monochromatic degree} of $v$, denoted by $\Delta_G^{\mathrm{mon}}(v)$, is the maximum number of edges incident to $v$ that share a common color. For two disjoint subsets $U, W \subseteq V(G)$, let $E(U,W)$ denote the set of edges with one end-vertex in $U$ and the other end-vertex in $W$, and $C(U, W)$ denote the set, and $c(U, W)$ the number of colors appearing on edges between $U$ and $W$. If $U = \{u\}$, we write $c(u, W)$ for brevity.

As a fundamental extremal case, compatible Euler tours in edge-colored eulerian graphs have been thoroughly studied. Kotzig~\cite{Kotzig} established the following landmark necessary and sufficient condition.

\begin{theorem}[Kotzig \cite{Kotzig}]\label{ThKo}
An edge-colored eulerian graph $G^c$ admits a compatible Euler tour if and only if, for every vertex $v \in V(G)$,
\[
\Delta^{\mathrm{mon}}(v) \le \frac{d_G(v)}{2}.
\]
\end{theorem}

Subsequently, Benkouar et al.~\cite{Benkouar} and, independently, Pevzner~\cite{Pevzner} provided polynomial-time algorithms for constructing such tours whenever Kotzig's condition holds.

While these results fully characterize compatible Euler tours, which require traversing every edge exactly once, the existence of the more general \emph{compatible spanning circuit}, which need only cover all vertices without necessarily covering all edges, remained largely open, even in the important class of edge-colored complete graphs. In this paper, we address this gap for edge-colored complete graphs $K_n^c$ ($n\ge 3$).

We recall the following definition, introduced in~\cite{Li2019, li_classification_2020}.

\begin{definition}\label{def:degenerate}
Let $G^c$ be an edge-colored graph. A nonempty subset $X \subseteq V(G)$ is called a \emph{degenerate set} of $G^c$ if there exists a function $\alpha: X \to \mathbb{N}$ such that for every edge $e = uv$:
\begin{itemize}
    \item[(1)] if $u, v \in X$, then $c(e) = \alpha(u)$ or $c(e) = \alpha(v)$;
    \item[(2)] if $u \in X$ and $v \in V(G) \setminus X$, then $c(e) = \alpha(u)$.
\end{itemize}
We say that the function $\alpha$ \emph{witnesses} the degeneracy of $X$ in $G^c$.
If such a set exists, $G^c$ is called \emph{semi-degenerate}. If $V(G)$ is the only degenerate set of $G^c$, then $G^c$ is called \emph{holo-degenerate}. If no degenerate set exists, then $G^c$ is called \emph{non-degenerate}.
\end{definition}

\begin{definition}\label{def:evenfactor}
Let $G^c$ be an edge-colored graph. A subgraph $F \subseteq G$ is called a \emph{compatible even subgraph} if every component of $F$ is nontrivial and admits a compatible Euler tour. If, in addition, $V(F) = V(G)$, then $F$ is called a \emph{compatible even factor} of $G^c$.
\end{definition}

Our main results are as follows.

\begin{theorem}\label{ThIfOnlyIf}
Let $K_n^c$ be an edge-colored complete graph with $n \ge 3$. Then $K_n^c$ admits a compatible spanning circuit if and only if $K_n^c$ has a compatible even factor and $K_n^c$ is either non-degenerate or holo-degenerate.
\end{theorem}

We remark that the condition ``$K_n^c$ has a compatible even factor'' in the above theorem cannot be omitted. Consider the edge-colored complete graph $K_{s+t}^c$ on $S\cup T$, where $|S|=s$, $|T|=t$, such that all edges in $K_n[S]\cup K_n[T]$ are red and all edges in $E(S,T)$ are blue. We claim that if $s,t\geq 2$, then $K_{s+t}^c$ is non-degenerate. Indeed, suppose that $X\subseteq V(K_{s+t})$ is a degenerate set with $\alpha$ a coloring which witnesses $K^c_{s+t}$. If $\alpha(x)=red$ with $x\in X$, say $x\in S$, then for any $y,y'\in T$, we must have $y,y'\in X$ and $\alpha(y)=\alpha(y')=blue$. But $c(yy')=red$, a contradiction. If $\alpha(x)=blue$ for some $x\in X$, say $x\in S$, then for any $x'\in S\backslash\{x\}$, $x'\in X$ and $\alpha(x')=red$, also a contradiction.
If $K_{s+t}^c$ admits a compatible spanning circuit $C$, say of length $l$, then the edges in $C$ are alternating in $K_n[S]\cup K_n[T]$ and in $E(S,T)$. It follows that $C$ has exactly $l/2$ edges in $E(S,T)$, $l/4$ edges in $K_n[S]$ and $l/4$ edges in $K_n[T]$. Thus we have $e(K_n[S])\geq l/4$ and $|T|\leq l/2$, and hence $t\leq s(s-1)$. This implies that if $t>s(s-1)$, then $K_{s+t}^c$ has no compatible spanning circuit.

\begin{theorem}\label{ThAlgorithmEvenFactor}
Given an edge-colored complete graph, there exists a polynomial-time algorithm that finds a compatible even subgraph with the maximum number of vertices, and among those, the maximum number of edges. Consequently, there exists a polynomial-time algorithm to determine whether an edge-colored graph has a compatible even factor.
\end{theorem}

\begin{theorem}\label{ThAlgorithmCompatibleCircuit}
There exists a polynomial-time algorithm to determine whether an edge-colored complete graph admits a compatible spanning circuit, and to construct such a circuit if it exists.
\end{theorem}

These results extend Kotzig's theorem to compatible spanning circuits in edge-colored complete graphs, providing both a complete characterization and an efficient construction algorithm.

The remainder of this paper is organized as follows. In Section~2, we present the necessary preliminaries and auxiliary results. In Section~3, we provide the proofs of the main theorems.

\section{Preliminaries}

In this section, we collect several lemmas that will be used in the proofs of our main results.

Let $G^c$ be an edge-colored graph and let $F$ be a compatible even factor of $G^c$. A 4-cycle $C$ formed by two edges in $E(G) \setminus E(F)$ and two edges from distinct components of $F$ is called an \emph{adjustable $4$-cycle} of $F$ if $F \triangle C$ is also a compatible even factor of $G^c$. Note that if $C$ is adjustable, then $F \triangle C$ has fewer components than $F$. We observe that a monochromatic 4-cycle with two edges from different components of $F$ is always adjustable.

The following lemma is central to our analysis.

\begin{lemma}\label{LeFactorTwoComponent}
Let $K_n^c$ be an edge-colored complete graph, and let $F$ be a compatible even factor of $K_n^c$ with the maximum number of edges. If $F$ has exactly two components, say $F_1$ and $F_2$, and $F$ has no adjustable $4$-cycles, then either $V(F_1)$ or $V(F_2)$ is a degenerate set of $K_n^c$.
\end{lemma}

\begin{proof}
Set $X = V(F_1)$ and $Y = V(F_2)$, and let $C_1, C_2$ be compatible Euler tours of $F_1, F_2$, respectively. For $x \in X$, denote by $x^-$ and $x^+$ a predecessor and a successor of $x$ on $C_1$, respectively. Note that $x$ may have more than one predecessor and more than one successor. We adopt the convention that whenever $x^-, x, x^+, x^{++}$ appear together, they appear consecutively in that order on $C_1$; the same applies to vertices in $Y$.

Define a partition $(X_0, X_1, X_2)$ of $X$ as follows:
\begin{align*}
X_0 &= \{x \in X : |c(x, Y)| = 1\}, \\
X_1 &= \{x \in X \setminus X_0 : \text{there exists a monochromatic triangle } x y_1 y_2 x \text{ with } y_1 y_2 \in E(F_2)\}, \\
X_2 &= X \setminus (X_0 \cup X_1).
\end{align*}
Define $(Y_0, Y_1, Y_2)$ analogously.

For $x \in X_0$, let $\alpha(x)$ be the unique color of the edges between $x$ and $Y$.

\begin{claim}\label{ClxinX0}
For each $x \in X_0$ with $\alpha = \alpha(x)$, there exists $y \in Y$ such that $c(y^- y) \ne \alpha$ and $c(y^+ y^{++}) \ne \alpha$, and either $c(x^- x) = \alpha$ or $c(x x^+) = \alpha$.
\end{claim}

\begin{proof}
The first assertion is immediate if $\alpha \notin c(F_2)$. If $\alpha \in c(F_2)$, say $c(y y^+) = \alpha$, then compatibility of $C_2$ gives $c(y^- y) \ne \alpha$ and $c(y^+ y^{++}) \ne \alpha$.

Now suppose $c(y^- y) \ne \alpha$ and $c(y^+ y^{++}) \ne \alpha$ for some $y \in Y$. If $c(x^- x) \ne \alpha$ and $c(x x^+) \ne \alpha$, then $(F - \{y y^+\}) \cup \{x y, x y^+\}$ is a compatible even factor with more edges than $F$, contradicting maximality. Hence either $c(x^- x) = \alpha$ or $c(x x^+) = \alpha$. %\hfill $\Box$
\end{proof}

The next claim extends the domain of $\alpha$ to $X_1$.

\begin{claim}\label{ClxinX1}
For each $x \in X_1$, there exists a color $\alpha(x)$ such that every monochromatic triangle containing $x$ and two consecutive vertices of $C_2$ has color $\alpha(x)$, and either $c(x^- x) = \alpha(x)$ or $c(x x^+) = \alpha(x)$.
\end{claim}

\begin{proof}
Suppose $x y_1 y_1^+ x$ and $x y_2 y_2^+ x$ are monochromatic triangles with $y_1, y_2 \in Y$ and $c(y_1 y_1^+) \ne c(y_2 y_2^+)$. Then
\[
F \setminus \{y_1 y_1^+, y_2 y_2^+\} \cup \{x y_1, x y_1^+, x y_2, x y_2^+\}
\]
is a compatible even factor with more edges than $F$, a contradiction. Thus all such triangles have the same color.

Let $x y y^+ x$ be monochromatic of color $\alpha$. Since $C_2$ is compatible, $c(y^- y) \ne \alpha$ and $c(y^+ y^{++}) \ne \alpha$. The second assertion follows as in Claim~\ref{ClxinX0}. %\hfill $\Box$
\end{proof}

For $x \in X_1$, define $\alpha(x)$ as the unique color of the monochromatic triangles containing $x$ and two consecutive vertices of $C_2$.

\begin{claim}\label{ClxinX2}
For each $x \in X_2$, either $c(x y) = c(y^- y)$ for all $y \in Y$, or $c(x y) = c(y y^+)$ for all $y \in Y$.
\end{claim}

\begin{proof}
Write $C_2 = y_1 y_2 \cdots y_s y_1$. Since $x \notin X_0$, there exist two consecutive vertices of $C_2$ joined to $x$ by edges of different colors, say $c(x y_s) \ne c(x y_1)$. We claim that either $c(x y_1) = c(y_1 y_2)$ or $c(x y_s) = c(y_{s-1} y_s)$; otherwise $(F - \{y_s y_1\}) \cup \{x y_1, x y_s\}$ is a compatible even factor with more edges, a contradiction.

Assume without loss of generality that $c(x y_1) = c(y_1 y_2)$. Then $c(x y_1) \ne c(y_s y_1)$ since $C_2$ is compatible. As $x \notin X_1$, the triangle $x y_1 y_2 x$ is not monochromatic, so $c(x y_2) \ne c(x y_1)$. If $c(x y_2) \ne c(y_2 y_3)$, then $(F - \{y_1 y_2\}) \cup \{x y_1, x y_2\}$ yields a larger compatible even factor, a contradiction. Thus $c(x y_2) = c(y_2 y_3)$. Repeating this argument gives $c(x y_i) = c(y_i y_{i+1})$ for all $i$ (indices modulo $s$). %\hfill $\Box$
\end{proof}

\begin{claim}\label{ClX0xx+}
If $x \in X_0$ and $c(x x^+) = \alpha := \alpha(x)$, then $x^+ \in X_0$ and $c(x^+ x^{++}) = \alpha(x^+)$.
\end{claim}

\begin{proof}
If $x^+ \notin X_0$, then there exists $y \in Y$ such that $c(x^+ y) \ne c(x^+ y^+)$. Either $c(x^+ x^{++}) \ne c(x^+ y)$ or $c(x^+ x^{++}) \ne c(x^+ y^+)$; assume by symmetry the former. If $c(x^+ y) \ne \alpha$, then
$(F - \{x x^+\}) \cup \{x y, x^+ y\}$ is a compatible even factor with more edges, a contradiction. Hence $c(x^+ y) = \alpha$. Recall that $c(x^+ y) \ne c(x^+ y^+)$. Assume that $c(x^+y^+)=\beta$ and $\beta\neq \alpha$. If $c(y^- y) \ne \alpha$,
then $c(y^+y^{++})=\beta$ (otherwise $(F-\{yy^+\})\cup \{x^+y,x^+y^+\}$ is a compatible even factor with more edges).
This implies that
$(F - \{x x^+, y y^+\}) \cup \{x y^+, x^+ y\}$ is a larger compatible even factor, a contradiction. Thus $c(y^- y) = \alpha$, but then $x x^+ y y^- x$ is an adjustable 4-cycle, again a contradiction.

Now assume $x^+ \in X_0$. If $\alpha(x^+) \ne c(x^+ x^{++})$, then by Claim~\ref{ClxinX0}, $\alpha(x^+) = c(x x^+) = \alpha$. Let $y \in Y$ satisfy $c(y^- y) \ne \alpha$ and $c(y^+ y^{++}) \ne \alpha$. Then $x x^+ y y^+ x$ is an adjustable 4-cycle, a contradiction. %\hfill $\Box$
\end{proof}

\begin{claim}\label{ClX1xx+}
If $x \in X_1$ and $c(x x^+) = \alpha := \alpha(x)$, then $x^+ \in X_1$ and $c(x^+ x^{++}) = \alpha(x^+)$.
\end{claim}

\begin{proof}
If $x^+ \in X_0$, repeated application of Claims~\ref{ClxinX0} and \ref{ClX0xx+} implies $x \in X_0$, a contradiction. Now suppose $x^+ \in X_2$. By Claim~\ref{ClxinX2}, assume without loss of generality that $c(x^+ u) = c(u u^+)$ for all $u \in Y$. Since $x \in X_1$, there is a monochromatic triangle $x y y^+ x$ of color $\alpha$. Then $c(x^+ y) = \alpha$, so $x x^+ y y^+ x$ is an adjustable 4-cycle, contradiction. Hence $x^+ \in X_1$.

If $\alpha(x^+) \ne c(x^+ x^{++})$, then by Claim~\ref{ClxinX1}, $\alpha(x^+) = c(x x^+) = \alpha$. Let $x y_1 y_1^+ x$ and $x^+ y_2 y_2^+ x^+$ be monochromatic triangles of color $\alpha$. If $c(x^+ y_1) = \alpha$, then $x x^+ y_1 y_1^+ x$ is adjustable; if $c(x^+ y_1^+) = \alpha$, then $x x^+ y_1^+ y_1 x$ is adjustable; both contradictions. Thus $c(x^+ y_1) \ne \alpha$ and $c(x^+ y_1^+) \ne \alpha$. A symmetric argument gives $c(x y_2) \ne \alpha$ and $c(x y_2^+) \ne \alpha$. Hence $y_2 \notin \{y_1^-, y_1, y_1^+\}$. Then
\[
(F-\{y_1y_1^+) \cup \{xy_1, xy_1^+, xy_2, x^+y_2\}
\]
is a compatible even factor with more edges, a contradiction. %\hfill $\Box$
\end{proof}

\begin{claim}\label{ClX2xx+}
If $x \in X_2$ satisfies $c(x y) = c(y y^+)$ for all $y \in Y$, then $x^+ \in X_2$ and $c(x^+ y) = c(y y^+)$ for all $y \in Y$.
\end{claim}

\begin{proof}
If $x^+ \in X_0 \cup X_1$, repeated application of Claims~\ref{ClX0xx+} and~\ref{ClX1xx+} forces $x \in X_0 \cup X_1$, a contradiction. Hence $x^+ \in X_2$. Suppose the conclusion fails. By Claim~\ref{ClxinX2}, we have $c(x^+ y) = c(y^- y)$ for all $y \in Y$.

We have $c(x y) = c(x^+ y^+) = c(y y^+)$ for all $y$. If $c(x^- x) \ne c(y y^+)$ and $c(x^+ x^{++}) \ne c(y y^+)$, then $x x^+ y^+ y x$ is an adjustable 4-cycle, a contradiction. Thus either $c(x^- x) = c(y y^+)$ or $c(x^+ x^{++}) = c(y y^+)$; assume the former.

Since $c(y y^+) \ne c(y^+ y^{++})$, we have $c(x y^+) = c(x^+ y^{++}) = c(y^+ y^{++})$, so $c(x^- x) \ne c(x y^+)$. If $c(x^+ x^{++}) \ne c(x^+ y^{++})$, then $x x^+ y^{++} y^+ x$ is adjustable, contradiction. Thus $c(x^+ x^{++}) = c(x^+ y^{++})$, so $c(x^+ x^{++}) \ne c(x^+ y^+)$. Then $(F - x x^+) \cup \{x y^+, x^+ y^+\}$ is a compatible even factor with more edges, a contradiction. %\hfill $\Box$
\end{proof}

\medskip
By Claims~\ref{ClX0xx+}--\ref{ClX2xx+}, we conclude that either $X = X_0$, $X = X_1$, or $X = X_2$; similarly, $Y = Y_0, Y_1$, or $Y_2$. Reversing orientations of $C_1$ and $C_2$ if necessary, we may assume:
\begin{itemize}
    \item if $X = X_0$ or $X_1$, then $\alpha(x) = c(x x^+)$ for all $x \in X$;
    \item if $X = X_2$, then $c(x y) = c(y y^+)$ for all $x \in X$ and $y \in Y$.
\end{itemize}
We will complete the proof by distinguish the three cases.
\begin{case}
    $X=X_0$ or $Y=Y_0$.
\end{case}
If $X=X_0$, then all edges between $x \in X$ and $Y$ have color $\alpha(x)$, and $c(x x^+) = \alpha(x)$. If for every $x_1 x_2 \in E(G[X]) \setminus E(F_1)$ we have $c(x_1 x_2) \in \{\alpha(x_1), \alpha(x_2)\}$, then $\alpha$ witnesses that $X$  is a degenerate set of $G^c$, as desired. Otherwise, there exists $x_1 x_2 \in E(G[X]) \setminus E(F_1)$ with $c(x_1 x_2) \ne \alpha(x_1)$ and $c(x_1 x_2) \ne \alpha(x_2)$.

If $\alpha(x_1) \ne \alpha(x_2)$, then for any $y \in Y$, $c(x_1 y) = \alpha(x_1) \ne \alpha(x_2) = c(x_2 y)$, so $F \cup \{x_1 x_2, x_1 y, x_2 y\}$ is a larger compatible even factor, contradiction. Thus $\alpha(x_1) = \alpha(x_2) := \alpha$. If $\alpha \in c(F_2)$, say $c(y y^+) = \alpha$, then both $c(y^- y)$ and $c(y^+ y^{++})$ are not $\alpha$; if $\alpha \notin c(F_2)$, the same holds. Then $(F - y y^+) \cup \{x_1 x_2, x_1 y, x_2 y^+\}$ is a larger compatible even factor, contradiction.

A similar contradiction can be obtained when $Y=Y_0$.
\begin{case}
  $X = X_2$ or $Y=Y_2$.
\end{case}
Assume that $X=X_2$. By Claim~\ref{ClxinX2}, all edges from $y \in Y$ to $X$ have color $c(y y^+)$, so $Y = Y_0$. A similar argument shows $Y$ is degenerate, a contradiction. By the symmetry between $X$ and $Y$, we also get a contradiction when $Y=Y_2$.
\begin{case}
$X = X_1$ and $Y=Y_1$.
\end{case}
For each $y \in Y$, let $\alpha(y)$ be the color of monochromatic triangles containing $y$ and two consecutive vertices of $C_1$. Reversing $C_2$ if needed, assume $\alpha(y) = c(y y^+)$ for all $y \in Y$.

Construct a digraph $D$ on $X \cup Y$ as follows: $(x, y) \in A(D)$ if there exists a successor $y^+$ of $y$ such that $x y y^+ x$ is monochromatic; $(y, x) \in A(D)$ if there exists a successor $x^+$ of $x$ such that $y x x^+ y$ is monochromatic. Note that $(x, y) \in A(D)$ implies $\alpha(x) = \alpha(y)$. Since $X = X_1$ and $Y=Y_1$, every vertex has out-degree at least 1. Hence $D$ contains a cycle in $D$. Let $C = x_1 y_1 x_2 y_2 \cdots x_t y_t x_1$ be a shortest cycle. Then $\alpha(x_i) = \alpha(y_i) := \alpha$ for all $i$. Let $x_i^+, y_i^+$ be the successors such that $x_i y_i y_i^+ x_i$ and $y_i x_{i+1} x_{i+1}^+ y_i$ are monochromatic.

If $t = 1$, then $x_1 y_1 y_1^+ x_1$ and $y_1 x_1 x_1^+ y_1$ are monochromatic $4$-cycles of color $\alpha$, so $x_1 x_1^+ y_1 y_1^+ x_1$ is an adjustable 4-cycle, a contradiction. Hence $t \ge 2$.

We have $c(x_i y_i^+) = c(y_i x_{i+1}^+) = \alpha$ for all $i$. If $c(y_i x_i^+) = \alpha$, then $y_i x_i x_i^+ y_i$ is monochromatic, giving $(y_i, x_i) \in A(D)$, contradicting the shortness of $C$. Thus $c(y_i x_i^+) \ne \alpha$, and similarly $c(x_{i+1} y_i^+) \ne \alpha$. The edges
\[
\{x_i y_i^+, y_i x_i^+, y_i x_{i+1}^+, x_{i+1} y_i^+ : i = 1, \dots, t\}
\]
form a compatible circuit in $G^c$ without using any edges of $F$. Together with $F$, this yields a compatible even factor with more edges than $F$, a final contradiction. %\hfill $\Box$
\end{proof}

\begin{lemma}\label{LeDegenerateSetCompatibleCircuit}
Let $G^c$ be an edge-colored graph, let $X$ be a degenerate set of $G^c$ with $\alpha: X\rightarrow C(G)$ being a witness. If $G^c[X]$ has a compatible spanning circuit $C = x_1 x_2 \cdots x_r x_1$, then either
\[
\alpha(x_i) = c(x_i x_{i+1}) \quad \text{for all } i,
\]
or
\[
\alpha(x_i) = c(x_{i-1} x_i) \quad \text{for all } i
\]
(indices modulo $r$).
\end{lemma}

\begin{proof}
By definition, $c(x_r x_1) = \alpha(x_1)$ or $c(x_r x_1) = \alpha(x_r)$. Assume without loss of generality that $c(x_r x_1) = \alpha(x_1)$. Compatibility of $C$ gives $c(x_1 x_2) \ne \alpha(x_1)$, and hence $c(x_1 x_2) = \alpha(x_2)$. Inductively, we obtain $c(x_{i-1} x_i) = \alpha(x_i)$ for all $i$. %\hfill $\Box$
\end{proof}

\begin{lemma}\label{LeDegenerateXtoYYtoZZtoX}
Let $K_n^c$ be an edge-colored complete graph, and let $F$ be a compatible even factor of $K_n^c$ with exactly three components $F_1, F_2, F_3$. Set $X = V(F_1)$, $Y = V(F_2)$, $Z = V(F_3)$. If $X$ is a degenerate set of $K_n^c[X \cup Y]$, $Y$ is a degenerate set of $K_n^c[Y \cup Z]$, and $Z$ is a degenerate set of $K_n^c[Z \cup X]$, then $K_n^c$ admits a compatible spanning circuit.
\end{lemma}

\begin{proof}
Let
\[
C_1 = x_1 x_2 \cdots x_r x_1, \quad
C_2 = y_1 y_2 \cdots y_s y_1, \quad
C_3 = z_1 z_2 \cdots z_t z_1
\]
be compatible Euler tours of $F_1, F_2, F_3$, respectively. Let $\alpha$ be a vertex-coloring on $V(K_n)$ such that $\alpha|_X, \alpha|_Y, \alpha|_Z$ witness the degeneracy of $X$ in $K_n^c[X \cup Y]$, $Y$ in $K_n^c[Y \cup Z]$,  and $Z$ in $K_n^c[Z \cup X]$, respectively.

By Lemma~\ref{LeDegenerateSetCompatibleCircuit}, after possibly reversing orientations, we may assume
\[
\alpha(x_i) = c(x_i x_{i+1}), \quad
\alpha(y_i) = c(y_i y_{i+1}), \quad
\alpha(z_i) = c(z_i z_{i+1})
\]
for all indices.

If there exist three distinct colors $\beta_1 \in c(F_1)$, $\beta_2 \in c(F_2)$, $\beta_3 \in c(F_3)$, say $\alpha(x_1) = \beta_1$, $\alpha(y_1) = \beta_2$, $\alpha(z_1) = \beta_3$, then
\[
C = x_1 y_1 z_1 x_1
\]
is a compatible circuit, and $F \cup E(C)$ is a compatible spanning eulerian subgraph, as desired.

Otherwise, no such three distinct colors exist. Since $|c(F_i)| \ge 2$ for each $i$, if $|c(F)| \ge 3$, Hall's theorem would yield three distinct colors appearing in $F_1, F_2, F_3$, respectively, a contradiction. Thus $|c(F)| = 2$. Let $c(F) = \{\beta_1, \beta_2\}$, and assume $\alpha(x_1) = \alpha(y_1) = \alpha(z_1) = \beta_1$ and $\alpha(x_2) = \alpha(y_2) = \alpha(z_2) = \beta_2$. Then
\[
C = x_1 y_2 z_1 x_2 y_1 z_2 x_1
\]
is a compatible circuit, and $F \cup E(C)$ is the desired spanning eulerian subgraph. %\hfill $\Box$
\end{proof}

\begin{lemma}\label{LeDegenerateXtoYXtoZ}
Let $K_n^c$ be an edge-colored complete graph, and let $F$ be a compatible even factor of $K_n^c$ with exactly three components $F_1, F_2, F_3$. Set $X = V(F_1)$, $Y = V(F_2)$, $Z = V(F_3)$. If $X$ is a degenerate set of both $K_n^c[X \cup Y]$ and $K_n^c[X \cup Z]$, then either $X$ is a degenerate set of $K_n^c$ or $K_n^c$ admits a compatible spanning circuit.
\end{lemma}

\begin{proof}
Let $C_1 = x_1 x_2 \cdots x_r x_1$ be a compatible Euler tour of $F_1$. Let $\alpha$ and $\beta$ be vertex-colorings on $X$ witnessing the degeneracy of $X$ in $K_n^c[X \cup Y]$ and in $K_n^c[X \cup Z]$, respectively. If $\alpha = \beta$, then $X$ is degenerate in $K_n^c$. So assume $\alpha \ne \beta$.

By Lemma~\ref{LeDegenerateSetCompatibleCircuit}, we may assume
\[
\alpha(x_i) = c(x_i x_{i+1}) \quad \text{and} \quad \beta(x_i) = c(x_{i-1} x_i)
\]
for all $i$. Choose arbitrary $y \in Y$ and $z \in Z$. Then
\[
c(x_1 y) = c(x_2 z) = \alpha(x_1),
\]
while $c(x_1 z) = \beta(x_1)$ and $c(x_2 y) = \alpha(x_2)$ are different from $\alpha(x_1)$. Therefore
\[
C = x_1 y x_2 z x_1
\]
is a compatible circuit, and $F \cup E(C)$ is a compatible spanning eulerian subgraph. %\hfill $\Box$
\end{proof}

\section{Proofs of the Main Theorems}\label{sect3}

\medskip\noindent
\textbf{Proof of Theorem~\ref{ThIfOnlyIf}}.

First, assume that $K_n^c$ admits a compatible spanning circuit $C = v_1 v_2 \cdots v_t v_1$. We claim that no nonempty proper subset of $V(K_n)$ is degenerate. Suppose $X \subset V(K_n)$ is degenerate, with compatible coloring $\alpha$. Since $C$ traverses between $X$ and $V(K_n) \setminus X$, choose indices such that $v_1, \dots, v_r \in X$ and $v_t, v_{r+1} \in V(K_n) \setminus X$. Then $c(v_t v_1) = \alpha(v_1)$ by degeneracy, while $c(v_1 v_2) \ne \alpha(v_1)$ by compatibility of $C$. Hence $c(v_1 v_2) = \alpha(v_2)$, and inductively $c(v_{i-1} v_i) = \alpha(v_i)$ for all $i \le r$. In particular, $c(v_r v_{r+1}) \ne \alpha(v_r)$, contradicting the compatibility of $\alpha$.

Conversely, assume that $K_n^c$ has no compatible spanning circuit. Let $F$ be a compatible even factor of $K_n^c$ with the maximum number of edges, and among those, the minimum number of components. Then $F$ has at least two components. If $F$ had an adjustable 4-cycle $C$, then $F \triangle C$ would have the same number of edges but fewer components, a contradiction. Thus, $F$ has no adjustable 4-cycles.

Let $\mathcal{F} = \{F_1, \dots, F_t\}$ be the components of $F$, with $t \ge 2$. For any two components $F_i, F_j$, the subgraph $F_i \cup F_j$ is a compatible even factor of $K_n^c[V(F_i) \cup V(F_j)]$ with no adjustable 4-cycles. By Lemma~\ref{LeFactorTwoComponent}, either $V(F_i)$ or $V(F_j)$ is degenerate in $K_n^c[V(F_i) \cup V(F_j)]$.

Define a digraph $D$ on $\mathcal{F}$ by $(F_i, F_j) \in A(D)$ if $V(F_i)$ is degenerate in $K_n^c[V(F_i) \cup V(F_j)]$. Then $D$ is a tournament. If $D$ contained a directed triangle, say $F_1 \to F_2 \to F_3 \to F_1$, then Lemma~\ref{LeDegenerateXtoYYtoZZtoX} would yield a compatible spanning circuit in $K_n^c[V(F_1) \cup V(F_2) \cup V(F_3)]$, which is a contradiction. Hence, $D$ is transitive. Let $F_1$ be the source. By Lemma~\ref{LeDegenerateXtoYXtoZ}, the coloring $\alpha$ compatible with $K_n^c[V(F_1) \cup V(F_2)]$ is also compatible with $K_n^c[V(F_1) \cup V(F_i)]$ for all $i \ge 2$. Thus, $V(F_1)$ is a degenerate set of $K_n^c$, as claimed. \hfill $\Box$

\medskip\noindent
\textbf{Proof of Theorem~\ref{ThAlgorithmEvenFactor}}.

\setcounter{claim}{0}

Let $G^c$ be an edge-colored graph. Fix $\epsilon > 0$ sufficiently small, say $\epsilon < 1 / |E(G)|^2$. We construct an auxiliary weighted graph $H$ as follows.

For each vertex $u \in V(G)$, create a graph $H^u$ with
\[
V(H^u) = X_1^u \cup X_2^u \cup Y_1^u \cup Y_2^u \cup \{z_1^u, z_2^u\},
\]
where
\[
X_i^u = \{x_i^{uv} : v \in N_G(u)\}, \quad
Y_i^u = \{y_i^{ua} : a \in N_G^c(u)\}, \quad i = 1,2.
\]
The edge set $E(H^u)=M^u\cup F_{\epsilon}^u\cup F_{\epsilon/2}^u\cup F_{1/2}^u$, where
\begin{align*}
M^u &= \{x_1^{uv} x_2^{uv} : v \in N_G(u)\} \cup \{y_1^{ua} y_2^{ua} : a \in N_G^c(u)\} \cup \{z_1^u z_2^u\}, \\
F_{\epsilon}^u &= \{x_2^{uv_1} x_2^{uv_2} : v_1, v_2 \in N_G(u),\; c(u v_1) \ne c(u v_2)\}, \\
F_{\epsilon/2}^u &= \{x_2^{uv} y_1^{ua} : v \in N_G(u),\; a \in N_G^c(u),\; c(u v) = a\}, \\
F_{1/2}^u &= \{y_2^{ua} z_1^u, y_2^{ua} z_2^u : a \in N_G^c(u)\}.
\end{align*}
Assign weights: $0$ to edges in $M^u$, $\epsilon$ to edges in $F_{\epsilon}^u$, $\epsilon/2$ to edges in $F_{\epsilon/2}^u$, and $1/2$ to edges in $F_{1/2}^u$.

Let $H$ be the disjoint union of all $H^u$ over $u \in V(G)$, with additional zero-weight edges
\[
\tilde{F} = \{x_1^{uv} x_1^{vu} : uv \in E(G)\}.
\]

We observe that $H$ has a perfect matching, namely, $M_0 = \bigcup_{u \in V(G)} M^u$.

\begin{claim}\label{ClTtoM}
If $T$ is a compatible even subgraph of $G^c$ with $r$ edges and $s$ vertices, then $H$ has a perfect matching of weight
$r \epsilon + s$.
\end{claim}

\begin{proof}
Start with $M_0$. For each component $\tilde{F}$ of $T$ with compatible Euler tour $u_1 u_2 \cdots u_t u_1$, define an $M_0$-alternating cycle
\[
C^{\tilde{F}} = x_1^{u_1 u_t} x_2^{u_1 u_t} x_2^{u_1 u_2} x_1^{u_1 u_2} x_1^{u_2 u_1} x_2^{u_2 u_1} x_2^{u_2 u_3} x_1^{u_2 u_3} \cdots x_1^{u_t u_{t-1}} x_2^{u_t u_{t-1}} x_2^{u_t u_1} x_1^{u_t u_1} x_1^{u_1 u_t}.
\]
For each $i$, the edges $x_1^{u_i u_{i-1}} x_2^{u_i u_{i-1}}$ and $x_2^{u_i u_{i+1}} x_1^{u_i u_{i+1}}$ are in $M^{u_i}$. Compatibility of $T$ gives $c(u_{i-1} u_i) \ne c(u_i u_{i+1})$, so $x_2^{u_i u_{i-1}} x_2^{u_i u_{i+1}} \in F_{\epsilon}^{u_i}$. Symmetric for the edge $x_1^{uv} x_1^{vu} \in \tilde{F}$.

Let $T_1, \dots, T_q$ be the components of $T$, and set
\[
M_1 = M_0 \triangle C^{T_1} \triangle \cdots \triangle C^{T_q}.
\]
Then $w(M_1) = r \epsilon$.

For each vertex $u$ in $T$, choose two consecutive edges incident to $u$, say $v_1 u$ and $u v_2$, with colors $a_1 = c(v_1 u) \ne a_2 = c(u v_2)$. Define an $M_1$-alternating cycle
\[
C^u = x_2^{u v_1} y_1^{u a_1} y_2^{u a_1} z_1^u z_2^u y_2^{u a_2} y_1^{u a_2} x_2^{u v_2} x_2^{u v_1}.
\]
Let $u_1, \dots, u_s$ be the vertices of $T$, and set
\[
M_2 = M_1 \triangle C^{u_1} \triangle \cdots \triangle C^{u_s}.
\]
Each vertex contributes weight $1$, so $w(M_2) = r \epsilon + s$. %\hfill $\Box$
\end{proof}

\begin{claim}\label{ClMtoT}
Let $M$ be a perfect matching of $H$ of weight $r \epsilon + s$, with $r, s \in \mathbb{N}$. Then $G^c$ has a compatible even subgraph with $r$ edges and at least $s$ vertices.
\end{claim}

\begin{proof}
Since $\epsilon$ is small, $r \epsilon < 1$ and $s = \lfloor w(M) \rfloor$. Choose $M$ maximizing $s$.

We first claim that if $M$ contains an edge of $F_{\epsilon}^u$, then it also contains some edges of $F_{1/2}^u$. Suppose $x_2^{u v_1} x_2^{u v_2} \in M$ but $M \cap F_{1/2}^u = \emptyset$. Then $z_1^u z_2^u \in M$ and $y_1^{u a} y_2^{u a} \in M$ for all $a \in N_G^c(u)$. Let $a_i = c(u v_i)$. The cycle
\[
C^u = x_2^{u v_1} y_1^{u a_1} y_2^{u a_1} z_1^u z_2^u y_2^{u a_2} y_1^{u a_2} x_2^{u v_2} x_2^{u v_1}
\]
is $M$-alternating and has weight $w(M) + 1$, contradicting maximality.

Let $T$ be the subgraph of $G$ induced by
\[
E(T) = \{uv \in E(G) : x_1^{uv} x_1^{vu} \in M\}.
\]
Since each $H^u$ has even order and $M$ is a perfect matching, $T$ is an even subgraph: every vertex has even degree in $T$.

For $u \in V(T)$, we show $\Delta_T^{\mathrm{mon}}(u) \le d_T(u)/2$. Since $x_1^{uv}$ is matched outside $H^u$ for some $v$, the vertex $x_2^{uv}$ is matched either within $X_2^u$ or to $Y_1^u$. In either case, $M$ contains edges of $F_{1/2}^u$, so $z_1^u z_2^u \notin M$.

Suppose $y_2^{u a_1} z_1^u, y_2^{u a_2} z_2^u \in M$. Then $y_1^{u a_1}$ and $y_1^{u a_2}$ are matched to vertices in $X_2^u$, say $x_2^{u v_1} y_1^{u a_1}, x_2^{u v_2} y_1^{u a_2} \in M$, with $a_1 \ne a_2$. The remaining edges in $M \cap F_{1/2}^u$ account for all other colors. Thus $M \cap F_{\epsilon/2}^u$ consists exactly of these two edges.

For each $x_2^{u w_1} x_2^{u w_2} \in M \cap F_{\epsilon}^u$, we have $c(u w_1) \ne c(u w_2)$. The edges $x_1^{u v} x_2^{u v}$ are in $M$ for all $v$ whose $x_2^{u v}$ is not used by $M \cap F_{\epsilon}^u$ or the two special edges. Hence $M \cap F_{\epsilon}^u$ pairs edges of $T$ incident to $u$ that have distinct colors. Therefore $\Delta_T^{\mathrm{mon}}(u) \le d_T(u)/2$. By Kotzig's theorem (Theorem~\ref{ThKo}), $T$ is a compatible even subgraph.

Moreover, $M \cap E(H^u)$ contains two edges of $F_{1/2}^u$, two edges of $F_{\epsilon/2}^u$, and $d_T(u)/2 - 1$ edges of $F_{\epsilon}^u$, with total weight $\epsilon d_T(u) + 1$. Hence
\[
w(M) = \sum_{u \in V(T)} (\epsilon d_T(u) + 1) = \epsilon |E(T)| + |V(T)|.
\]
Thus $|E(T)| = r$ and $|V(T)| = s$. %\hfill $\Box$
\end{proof}

\medskip
Now let $M$ be a maximum-weight perfect matching of $H$. By Claims~\ref{ClTtoM} and~\ref{ClMtoT}, the edges $\{uv \in E(G): x_1^{uv} x_1^{vu} \in M\}$ form a compatible even subgraph $T$ of $G^c$ with the maximum number of vertices, and among those, the maximum number of edges. Thus $G^c$ has a compatible even factor if and only if $w(M) \ge n$. Since maximum-weight perfect matching in a weighted graph can be found in polynomial time (see, e.g.,~\cite{Kolmogorov}), the theorem follows. \hfill $\Box$

\medskip\noindent
\textbf{Proof of Theorem~\ref{ThAlgorithmCompatibleCircuit}}.

Given an edge-colored complete graph $K_n^c$, we proceed as follows.

\noindent\textbf{Step 1:} Construct the auxiliary weighted graph $H$ as in the proof of Theorem~\ref{ThAlgorithmEvenFactor}.

\noindent\textbf{Step 2:} Find a maximum-weight perfect matching $M$ of $H$. If $w(M) < n$, then $K_n^c$ has no compatible even factor, hence no compatible spanning circuit; terminate. Otherwise, proceed to Step 3.

\noindent\textbf{Step 3:} Let $T$ be the subgraph of $K_n$ induced by the edges $uv \in E(K_n)$ for which $x_1^{uv} x_1^{vu} \in M$. Then $T$ is a compatible even factor with the maximum number of edges.

\noindent\textbf{Step 4:} While $T$ contains an adjustable 4-cycle $C$, replace $T$ by $T \triangle C$. Since each replacement reduces the number of components, this process terminates after at most $\omega(T)$ iterations. Finding an adjustable 4-cycle or deciding that none exists takes $O(|E(T)|^2)$ time.

\noindent\textbf{Step 5:} If $T$ is connected, then $T$ admits a compatible Euler tour, which is a compatible spanning circuit of $K_n^c$; terminate.

\noindent\textbf{Step 6:} If $T$ is not connected, construct the auxiliary digraph $D$ as in the proof of Theorem~\ref{ThIfOnlyIf}. Then $D$ is a transitive tournament. The source of $D$ corresponds to a degenerate set of $K_n^c$, and the algorithm terminates.

The proof of the theorem is complete. \hfill $\Box$


\begin{thebibliography}{99}

\bibitem{Ahuja}
S.K. Ahuja, Algorithms for routing and channel assignment in wireless infrastructure networks, Ph.D. thesis, Univ. Arizona, 2010.

\bibitem{Benkouar}
A. Benkouar, Y. Manoussakis, V.Th. Paschos, and R. Saad, Hamiltonian problems in edge-colored complete graphs and eulerian cycles in edge-colored graphs: some complexity results, \emph{RAIRO Oper. Res.} \textbf{30} (1996), 417--438.

\bibitem{Bondy}
J.A. Bondy and U.S.R. Murty, \emph{Graph Theory}, Graduate Texts in Mathematics, vol. 244, Springer, New York, 2008.

\bibitem{Catlin}
P.A. Catlin, Supereulerian graphs: a survey, \emph{J. Graph Theory} \textbf{16} (1992), 177--196.

%\bibitem{Edmonds}
%J. Edmonds, Paths, trees, and flowers, \emph{Canad. J. Math.} \textbf{17} (1965), 449--467.

\bibitem{Kolmogorov}
V. Kolmogorov, Blossom V: A new implementation of a minimum cost perfect matching algorithm, \emph{Math. Prog. Comp.} \textbf{1} (1) (2009), 43--67.

\bibitem{Kotzig}
A. Kotzig, Moves without forbidden transitions in a graph, \emph{Mat. \v Casopis Sloven. Akad. Vied} \textbf{18} (1968), 76--80.

\bibitem{Lai}
H.-J. Lai, Y. Shao, and H. Yan, An update on supereulerian graphs, \emph{WSEAS Trans. Math.} \textbf{12} (2013), 926--940.

\bibitem{Li2019}
R. Li, H. Broersma, and S. Zhang, Properly edge-colored theta graphs in edge-colored complete graphs, \emph{Graphs Combin.} \textbf{35} (2019), 261--286.

\bibitem{li_classification_2020}
R. Li, B. Li, and S. Zhang, A classification of edge-colored graphs based on properly colored walks, \emph{Discrete Appl. Math.} \textbf{283} (2020), 590--595.

\bibitem{Pevzner}
P.A. Pevzner, \emph{Computational Molecular Biology: An Algorithmic Approach}, MIT Press, Cambridge, MA, 2000.

\bibitem{Pulleyblank}
W.R. Pulleyblank, A note on graphs spanned by eulerian graphs, \emph{J. Graph Theory} \textbf{3} (1979), 309--310.

\bibitem{Sankararaman}
S. Sankararaman, A. Efrat, and S. Ramasubramanian, On channel discontinuity-constraint routing in wireless networks, \emph{Ad Hoc Networks} \textbf{13} (2014), 153--169.

\bibitem{Szachniuk1}
M. Szachniuk, M.C. De Cola, G. Felici, and J. Blazewicz, The orderly colored longest path problem -- a survey of applications and new algorithms, \emph{RAIRO-Oper. Res.} \textbf{48} (2014), 25--51.

\bibitem{Szachniuk2}
M. Szachniuk, M. Popenda, R.W. Adamiak, and J. Blazewicz, An assignment walk through 3D NMR spectrum, in: \emph{Proc. 2009 IEEE Symposium on Computational Intelligence in Bioinformatics and Computational Biology} (2009), 215--219.

\bibitem{Tseng}
I.L. Tseng, H.W. Chen, and C.I. Lee, Obstacle-aware longest path routing with parallel MILP solvers, in: \emph{Proc. WCECS-ICCS} \textbf{2} (2010), 827--831.

\end{thebibliography}
\end{document}